\documentclass[11pt]{amsart}

\usepackage{moreverb,url}

\usepackage{amssymb}
\usepackage{amsmath}
\usepackage{amsthm}
\usepackage{amsfonts} 

\usepackage{mathrsfs}
\usepackage{mathtools}
\usepackage{dsfont}
\usepackage{esint}
\usepackage[normalem]{ulem}
\usepackage{marginnote}
\usepackage{array}
\usepackage{soul}
\usepackage{comment}

\usepackage[utf8]{inputenc}  
\usepackage[T1]{fontenc}  

\usepackage{booktabs} 

\usepackage{MnSymbol}

\usepackage{xpatch}

\NewCommandCopy{\subsectionnotoc}{\subsection}
\xpatchcmd{\subsectionnotoc}{{2}}{{1001}}
  {}
  {\PackageError{main}{Patch fuer subsectionnotoc fehlgeschlagen}{}}

\usepackage{longtable}

\usepackage[all]{xy}

\usepackage[english]{babel} 
\usepackage[text={170.5mm,226mm},%
papersize={210mm,280mm},%
columnsep=12pt,%
headsep=21pt,%
centering]{geometry}
\usepackage[
    backend=biber,
    style=numeric,
    url=false,
    doi=true,
    isbn=false
]{biblatex}

\usepackage{xargs}

\usepackage{csquotes}
\usepackage{stmaryrd}

\usepackage{enumitem}

\usepackage[colorlinks,bookmarksopen,bookmarksnumbered,citecolor=blue,urlcolor=blue]{hyperref}
\usepackage[nameinlink]{cleveref}

\Crefname{assumption}{Assumption}{Assumptions}
\Crefname{counterexample}{Counterexample}{Counterexamples}
\Crefname{example}{Example}{Examples}
\Crefname{definition}{Definition}{Definitions}
\Crefname{section}{Section}{Sections}
\Crefname{lemma}{Lemma}{Lemmata}
\Crefname{proposition}{Proposition}{Propositions}
\Crefname{theorem}{Theorem}{Theorems}
\Crefname{corollary}{Corollary}{Corollaries}
\Crefname{remark}{Remark}{Remarks}
\Crefname{known}{Known Result}{Known Results}
\Crefname{caveat}{Caveat}{Caveats}

\theoremstyle{plain}
\newtheorem{theorem}{Theorem}[section]
\newtheorem{corollary}[theorem]{Corollary}
\newtheorem{proposition}[theorem]{Proposition}
\newtheorem{lemma}[theorem]{Lemma}

\theoremstyle{definition}
\newtheorem{definition}[theorem]{Definition}

\theoremstyle{remark}
\newtheorem{remark}[theorem]{Remark}
\newtheorem{example}[theorem]{Example}

\theoremstyle{definition}
\theoremstyle{remark}

\numberwithin{equation}{section}

\AddToHook{env/theorem/begin}
  {\crefalias{theorem}{theorem}}

\AddToHook{env/corollary/begin}
  {\crefalias{theorem}{corollary}}

\AddToHook{env/proposition/begin}
  {\crefalias{theorem}{proposition}}

\AddToHook{env/lemma/begin}
  {\crefalias{theorem}{lemma}}

\AddToHook{env/known/begin}
  {\crefalias{theorem}{known}}

\AddToHook{env/definition/begin}
  {\crefalias{theorem}{definition}}

\AddToHook{env/assumption/begin}
  {\crefalias{theorem}{assumption}}

\AddToHook{env/caveat/begin}
  {\crefalias{theorem}{caveat}}

\newcommand{\N}{\mathbb{N}}

\newcommand{\Q}{\mathbb{Q}}

\mathchardef\emptyset="001F

\newcommand{\restr}{\!\upharpoonright\!}

\newcommand{\dom}{\mathrm{dom}}

\newcommand{\pair}[2]{\langle #1,#2\rangle}

\newcommand{\Comp}{\mathsf{Comp}}

\newcommand{\B}{\mathbb{N}^{\mathbb{N}}}
\newcommand{\pref}{\operatorname{pre}}
\newcommand{\leW}{\le_{\mathrm W}}
\newcommand{\eqW}{\equiv_{\mathrm W}}
\newcommand{\leT}{\le_{\mathrm T}}
\newcommand{\concat}{\mathbin{{}^\frown}}
\newcommand{\code}[1]{\overline{#1}}
\newcommand{\LPO}{\mathrm{LPO}}

\newcommand{\supp}{\mathrm{supp}}

\newcommand\BibTeX{{\rmfamily B\kern-.05em \textsc{i\kern-.025em b}\kern-.08em
T\kern-.1667em\lower.7ex\hbox{E}\kern-.125emX}}

\title{\bf Right Cancellation for the Gödel Problem}

\begin{document}

\author[C.~Sorg]{Christopher Sorg$^1$}
	\address[C.~Sorg]{
		\textup{Chair for Theoretical computer science, mathematics, and operations research}
		\newline \indent
		\textup{Department of Computer Science} \newline \indent
		\textup{University of the Bundeswehr Munich}
		\newline \indent
		\textup{85577 Neubiberg, Germany}}

\email{{\href{mailto:chr.sorg@unibw.de}{\textcolor{blue}{\texttt{chr.sorg@unibw.de}}}}
}

\footnotetext[1]{Inf1, University of the Bundeswehr Munich, Werner-Heisenberg-Weg 39, 85577 Neubiberg, Germany}

\begin{abstract}
We give a negative answer to a question of Patrick Uftring. There exist Weihrauch problems \(f,g\) such that \(f\star G\leq_{\mathrm W}g\star G\) and \(f\not\leq_{\mathrm W}g\), where \(G\) is the Gödel problem. The domain of \(f\) can be chosen countably infinite, closed, and discrete. We characterize unrestricted cancellation by the existence of computable synchronized lifts and construct a total computable map $\Psi$ whose value $\Psi(x)$ is an eventually constant binary sequence for every helper input $x$ over the chosen domain, and whose restriction to those inputs admits no computable synchronized lift on that domain. We also prove a sufficient condition for cancellation for a specified helper reduction.
\end{abstract}

\maketitle

\begin{center}\small
\end{center}
\tableofcontents

\section{Introduction}

The Gödel problem \(G\) takes a computable sequence of natural numbers, given by its values, and returns an ordinary program index for that sequence. Brattka studied its Weihrauch degree in connection with Gold's work on language identification in the limit \cite[Sec.~1 and Thm.~1]{Brattka23} \cite[Thm.~I.5]{Gold67}. The compositional product \(f\star G\) captures what can be computed by one call to \(G\) followed by one call to \(f\), with the second query allowed to depend on the first answer \cite[Def.~4.1]{BGM12} \cite[Cor.~3.7]{BrattkaPauly}.

Uftring proved that \(f\star G\leq_{\mathrm W}g\star G\) implies \(f\leq_{\mathrm W}g\) if the finite strings that extend to members of \(\operatorname{dom}(f)\) form a computably enumerable set. He asked whether the implication holds without this hypothesis \cite[Thm.~3 and Question~1]{Uftring}. We answer this question negatively in \Cref{thm:negative}. There are Weihrauch problems \(f\) and \(g\) such that
\[
    f\star G\leq_{\mathrm W}g\star G \quad\text{and}\quad
    f\nleq_{\mathrm W}g,
\]
with \(\operatorname{dom}(f)\) a countably infinite closed discrete subset of $\N^\N$. This includes that order reflection for $[f] \mapsto [f \star G]$ fails in general. We strengthen this result even more in \Cref{cor:InjFail}, showing that our counterexample can be generalized, such that even injectivity on a comparable pair fails, meaning, that there exist problems $f,g$, such that
\[
    g<_{\mathrm W}f\quad\text{and}\quad g\star G\equiv_{\mathrm W}f\star G,
\]
again with \(\operatorname{dom}(f)\) a countably infinite closed discrete subset of $\N^\N$.

Using Uftring's normal form \cite[Lem.~4]{Uftring}, we express cancellation as a uniform index-selection problem. The counterexample uses Kleene's recursion theorem with parameters \cite[Thm.~1.2]{Terwijn18} to diagonalize against every computable selection. We also prove a finite-dimensional sufficient condition for cancellation in terms of a given reduction in that normal form, and obtain local cancellation on a dense open part of any Baire source domain. The local argument parallels Le Roux and Pauly's use of Baire category to prove absorption for closed choice on the natural numbers \cite[Thm.~2.4]{LeRouxPauly15}.

\section{Preliminaries}

We take \(0\in\N\). We equip the Baire space \(\B\) with the product topology of discrete \(\N\). For a finite string \(\sigma\in\N^{<\N}\), where $\N^{<\N}=\bigcup_{n \in \N} \N^n$, the notation \(\sigma\preceq x\) means that \(x\) extends \(\sigma\). The basic cylinder \([\sigma]=\{x:\sigma\preceq x\}\) is open and closed (here we sometimes call a basic relative cylinder a \textit{patch} in the following). We write \(x\restr n\) for the prefix of length \(n\), \(\varepsilon\) for the empty string, and \(\concat\) for concatenation. For a set $S$, a \textit{stream} (over $S$) is an element of $S^\N$.

Fix a computable pairing bijection \(\N^2\to\N\) with computable projections. If \(x\in\B\) is viewed as an array, its \(i\)-th row is \(\pi_i(x)(n)=x(\pair{i}{n})\). We also use computable pairings of Baire-space points, for instance interleaving. In a mixed pair \(\pair{a}{y}\) with \(a\in\N\), the number is coded by \(\code{a}=(a,0,0,\ldots)\), so pairs of this form are Baire-space points with computable projections.

Fix an acceptable numbering \((\varphi_a)_{a\in\N}\) of the partial computable functions \(\subseteq \N\to\N\), with the associated effective enumeration of oracle programs. Acceptability includes universal simulation and effective parameter insertion (the \(s\)-\(m\)-\(n\) property). In particular, a finite tuple of integers, rationals, or ordinary program indices can be inserted into a fixed program scheme to obtain an ordinary index effectively. A partial map on Baire space is computable if one oracle program, given any input in its domain and a requested output coordinate, computes that coordinate. Every such map is continuous on its domain because each convergent coordinate computation asks only finitely many oracle questions. For a natural-number output we use the same convention with \(\code{a}\) as the output. We write \(u\leT v\) when \(u\) is computable with oracle \(v\). A set of finite strings is computably enumerable if a program can list exactly its members, with repetition allowed.

A space is \emph{Baire} if every countable intersection of dense open sets is dense. Equivalently, no nonempty open set is covered by countably many closed sets with empty interior. To see that open subspaces of a Baire space \(X\) are Baire, let \(W\) be dense open in an open subspace \(U\). Then \(W\cup(X\setminus\overline U)\) is dense open in \(X\), so the dense-intersection property of \(X\) applies and restricts back to \(U\), see e.g. \cite[Prop.~8.3, Thm.~8.4]{Kec95}. The Baire category theorem makes every completely metrizable space Baire. Inside a given nonempty open set one can choose successively nested nonempty closed balls with radii tending to zero, with each ball contained in the next prescribed dense open set and in the interior of the preceding ball. Completeness supplies a common point. A complete metric for a countable product is obtained by truncating each complete factor metric at \(1\) and taking a sum with weights \(2^{-i-1}\).

$\N^\N$ is completely metrizable by the metric \(d(x,y)=2^{-\min\{n:x(n)\ne y(n)\}}\) for \(x\ne y\). A \(G_\delta\) subspace is a countable intersection of open sets and is also completely metrizable. For the latter fact, write it as \(\bigcap_n U_n\). Omit the factors with \(U_n=\B\) and embed the intersection as the graph of \(x\mapsto (1/d(x,\B\setminus U_n))_n\) in \(\B\times\mathbb{R}^{\N}\). The graph is closed, since convergence to a point outside any \(U_n\) would make its corresponding reciprocal coordinate unbounded. Its graph topology agrees with the subspace topology. The empty case is immediate. A space that is both separable and completely metrizable is called \emph{Polish}.

\begin{definition}
A \emph{problem} is a partial multivalued map $f:\subseteq\mathbb N^{\mathbb N}\rightrightarrows\mathbb N^{\mathbb N}$. We write $\operatorname{dom}(f)$ for the inputs $x$ with $f(x)\ne\varnothing$. For $A\subseteq\mathbb N^{\mathbb N}$, the restriction $f\upharpoonright A$ has domain $\operatorname{dom}(f)\cap A$ and value $f(x)$ there. We write $f\leq_{\mathrm W}g$ if there are partial computable maps $K,P: \subseteq \B \to \B$ such that
\[
    \bigl( \forall x\in\operatorname{dom}(f) \bigr) \, \bigl( K(x)\in\operatorname{dom}(g) \ \land \ (\forall y\in g(K(x))) \, P(\langle x,y\rangle)\in f(x) \bigr).
\]
A membership assertion for an output of a partial map includes definedness. The maps $K$ and $P$ are the instance and solution transformers. Mutual reducibility is denoted by $\equiv_{\mathrm W}$, and its equivalence classes are the Weihrauch degrees.
\end{definition}

For multivalued maps the composition \(f_0\circ g_0\) has domain \(\{x\in\dom(g_0):g_0(x)\subseteq\dom(f_0)\}\) and value \(\bigcup_{y\in g_0(x)}f_0(y)\) there. The \emph{compositional product} \(f\star g\) is the greatest degree of a composition \(f_0\circ g_0\) with \(f_0\leW f\) and \(g_0\leW g\), meaning
\[
    f \star g := \max_{\leW} \{f_0 \circ g_0 : f_0 \leW f \, \land \, g_0 \leW g \}.
\]
The maximum exists by \cite[Cor.~3.7]{BrattkaPauly}.

\begin{lemma}[Sequential form]\label{lem:seq}
Let $F,f,g$ be problems. $F\leq_{\mathrm W}f\star g$ holds if and only if there are partial computable maps $Q,U,V:\subseteq \B \to \B$ such that, for every $x\in\operatorname{dom}(F)$,
\begin{align*}
 Q(x)&\in\operatorname{dom}(g),\\
 U(x,v)&\in\operatorname{dom}(f)
     &&(v\in g(Q(x))),\\
 V(x,v,y)&\in F(x)
     &&(v\in g(Q(x)),\ y\in f(U(x,v))).
\end{align*}
\end{lemma}

\begin{proof}
Suppose $Q,U,V$ have the stated properties. Define
\begin{align*}
 g_0(x)&=\{\langle x,v\rangle:v\in g(Q(x))\}
     &&(x\in\operatorname{dom}(F)),\\
 f_0(\langle x,v\rangle)&=\{V(x,v,y):y\in f(U(x,v))\}
     &&(x\in\operatorname{dom}(F),\ v\in g(Q(x))).
\end{align*}
These formulas specify the respective domains. The instance transformers $Q$ and $\langle x,v\rangle\mapsto U(x,v)$ and the displayed output rules give $g_0\leq_{\mathrm W}g$ and $f_0\leq_{\mathrm W}f$. For each $x\in\operatorname{dom}(F)$ we have $g_0(x)\subseteq\operatorname{dom}(f_0)$ and $(f_0\circ g_0)(x)\subseteq F(x)$. Hence $F\leq_{\mathrm W}f_0\circ g_0\leq_{\mathrm W}f\star g$.

Conversely, choose $g_0\leq_{\mathrm W}g$ and $f_0\leq_{\mathrm W}f$ whose composition represents $f\star g$. Let $(A,B)$ reduce $F$ to $f_0\circ g_0$ and let $(K_g,P_g)$ and $(K_f,P_f)$ witness the two reductions. Define, on the corresponding legal inputs,
\begin{align*}
 Q(x)&=K_g(A(x)),\\
 u(x,v)&=P_g(\langle A(x),v\rangle),\\
 U(x,v)&=K_f(u(x,v)),\\
 V(x,v,y)&=B(\langle x,P_f(\langle u(x,v),y\rangle)\rangle).
\end{align*}
Legality gives $u(x,v)\in g_0(A(x))\subseteq\operatorname{dom}(f_0)$ for every $v\in g(Q(x))$. If $y\in f(U(x,v))$, then $P_f(\langle u(x,v),y\rangle)\in(f_0\circ g_0)(A(x))$. The defining condition for $(A,B)$ gives $V(x,v,y)\in F(x)$.
\end{proof}

\section{The Gödel problem and its helpers}

We write \(\Comp=\{p\in\B:(\exists a)\,\varphi_a=p\}\) for short in the following. The \emph{G\"odel problem} \(G\) has domain \(\Comp\) and returns the ordinary indices \(G(p)=\{a:\varphi_a=p\}\). Its Baire-valued output is \(\code{a}\), and we use \(a\in G(p)\) as shorthand. This definition of the Gödel problem origins in \cite[Sec.~1]{Brattka23}.

Let \(\zeta:\subseteq \B \to \B\) be defined on the sequences with infinitely many nonzero entries, so having domain $\{u \in \B : \bigl( \forall m \in \N \bigr) \bigl( \exists n \geq m \bigr) \, \bigl( u(n) > 0 \bigr) \}$. It deletes every $0$ and subtracts \(1\) from each remaining entry in order. We call such a sequence \(u\) a \emph{delayed name} of \(z\) if \(\zeta(u)=z\). The canonical delayed name \(\widehat z\) has \(\widehat z(n)=z(n)+1\). We also use \(\zeta\) on a finite string with the same deletion and subtraction rule.

\begin{definition}[Helper problem]\label{def:helper}
For $D\subseteq\mathbb N^{\mathbb N}$, let $X_D$ be the set of arrays $x$ satisfying
\[
	\pi_0(x)\in\mathrm{Comp},\quad \bigl( \forall a\in G(\pi_0(x))\bigr) \, \bigl( \pi_{a+1}(x)\in\operatorname{dom}(\zeta) \ \land \ \zeta(\pi_{a+1}(x))\in D\bigr).
\]
The $0$th row $\pi_0(x)$ is the \emph{spine}. Relative to this spine, row $a+1$ is \emph{selected} if $a\in G(\pi_0(x))$, and \emph{unselected} otherwise. Unselected rows are unrestricted. Raw entries are the entries before decoding. For a problem $f$ with $D=\operatorname{dom}(f)$, the helper $H_f$ has domain $X_D$ and value
\[
	H_f(x)=\{\langle a,y\rangle:a\in G(\pi_0(x)),\ y\in f(\zeta(\pi_{a+1}(x)))\}.
\]
\end{definition}

This is the helper of \cite[Def.~5]{Uftring}. If $(K,P)$ witnesses $H_f\leq_{\mathrm W}H_g$, call $\pi_0(x)$ the source spine and $\Psi(x)=\pi_0(K(x))$ the target spine. The map $\Psi$ is computable on $X_D$ and takes values in $\mathrm{Comp}$ by legality of $K(x)$.

We now include the normal-form proof from the definition.

\begin{lemma}[Delay coding]\label{lem:delay}
If \(U:\subseteq\B\times\N\to\B\) is partial computable, there is a total computable \(\Delta_U:\B\times\N\to\B\) with \(\zeta(\Delta_U(x,a))=U(x,a)\) whenever \(U(x,a)\) is defined.
\end{lemma}

\begin{proof}
At each stage run another step of the computation of the next unreported output coordinate. Emit \(0\) unless that coordinate has just returned a value \(m\), in which case emit \(m+1\) and continue to the following coordinate. Each stage is finite. When all coordinates converge, each is eventually emitted in order.
\end{proof}

\begin{proposition}[Helper normal form {\cite[Lem.~4]{Uftring}}]
\label{prop:normal}
For every problem \(f:\subseteq \B \rightrightarrows \B\), \(H_f\eqW f\star G\).
\end{proposition}

\begin{proof}
For \(x\in X_D\), query \(G\) on \(\pi_0(x)\), use its answer \(a\) to query \(f\) on \(\zeta(\pi_{a+1}(x))\), and pair \(a\) with the \(f\)-answer. This gives \(H_f\leW f\star G\) by \Cref{lem:seq}. For the converse, take a representative \(F\) of \(f\star G\) and its sequential form. Write \(Q(x)\) for its first query, \(U(x,a)\) for its second query, and \(V(x,a,y)\) for its output operation. Construct an array with spine \(Q(x)\) and row \(a+1\) equal to \(\Delta_U(x,a)\). For every possible \(G\)-answer \(a\), the corresponding row decodes to the legal instance \(U(x,a)\). Hence the array is in \(X_D\), and an \(H_f\)-answer \(\pair{a}{y}\) gives \(V(x,a,y)\in F(x)\).
\end{proof}

For \(D\subseteq\B\) write \(\pref(D)=\{\sigma:D\cap[\sigma]\ne\varnothing\}\). We call \(D\) \emph{computably overt} if \(\pref(D)\) is computably enumerable, as in \cite[Def.~6]{Uftring}. Uftring proved cancellation when \(\dom(f)\) is computably overt and asked whether
\begin{equation}\label{eq:question}
        f\star G\leW g\star G\quad\Longrightarrow\quad f\leW g
\end{equation}
holds for arbitrary \(f,g\) \cite[Thm.~3 and Question~1]{Uftring}. By \Cref{prop:normal}, the premise in \eqref{eq:question} is equivalent to \(H_f\leW H_g\).

\section{Synchronized lifts and two cancellation criteria}
We now begin to develop a bit of theory to gain intuition on how ''solutions'' to \eqref{eq:question} have to behave. This way we hope that the form of the counterexample to \eqref{eq:question} needed will become more clear; this was also the way how we developed it originally. The theory is mainly for the analytical character of a

\begin{definition}[Computable Synchronized Lift]\label{def:lift}
For $E\subseteq D$, a map $J:E\to X_D$ is \emph{synchronized} if
\[
	\bigl(\forall z\in E\bigr)\, \bigl( \forall a\in G(\pi_0(J(z)))\bigr)\, \bigl( \zeta(\pi_{a+1}(J(z)))=z \bigr).
\]
For a computable map $\Psi:X_D\to\mathrm{Comp}$, a \emph{computable synchronized lift for $\Psi$ on $E$} consists of computable maps $J:E\to X_D$ and $b:E\to\mathbb N$ such that $J$ is synchronized and
\[
	\bigl( \forall z\in E \bigr) \, \bigl( \varphi_{b(z)}=\Psi(J(z)) \bigr).
\]
Computability on a displayed domain means that the restriction of one partial computable map has the stated values there. The equality of streams requires $\varphi_{b(z)}$ to be total.
\end{definition}

For each fixed $p\in\mathrm{Comp}$, define the computable map $I_p$ by
\[
	\pi_0(I_p(z))=p,\quad \pi_{a+1}(I_p(z))=\widehat z\quad(a\in\mathbb N).
\]
Then $I_p$ is synchronized on $D$. More generally, if $J$ is synchronized on $E$ and $D=\operatorname{dom}(f)$, then
\[
	H_f(J(z))=\{\langle a,y\rangle: a\in G(\pi_0(J(z))),\ y\in f(z)\}
\]
for $z \in E$.

\begin{example}
Fix $r\in\mathbb N$ and set $\Psi(x)(n)=\pi_{r+1}(x)(0)$ at every $n$. Let $e(k)$ be an index for the ordinary constant program $n\mapsto k$, chosen computably in $k$ by parameter insertion. Then
\[
	\Psi(I_p(z))=(z(0)+1)^\omega=\varphi_{e(z(0)+1)}.
\]
Thus $(I_p,z\mapsto e(z(0)+1))$ is a computable synchronized lift for every $D$ and every fixed computable $p$. The index may vary with $z$.
\end{example}

\begin{lemma}[Using a lift]\label{lem:use-lift}
Suppose \(K,P:\subseteq \B \to \B\) witness \(H_f\leW H_g\) and \(\Psi=\pi_0\circ K\) on \(X_D\). If \(\Psi\) has a computable synchronized lift on \(E\subseteq D\), then \(f\restr E\leW g\).
\end{lemma}

\begin{proof}
Let $(J,b)$ be the lift on $E$ and put $x=J(z)$ for $z\in E$. Then
\[
	b(z)\in G(\Psi(x))=G(\pi_0(K(x))).
\]
Since $K(x)\in X_{\operatorname{dom}(g)}$, the instance transformer $z\mapsto L(z):=\zeta(\pi_{b(z)+1}(K(J(z))))$ is defined on $E$ and satisfies $L(z)\in\operatorname{dom}(g)$. For each $y\in g(L(z))$, $\langle b(z),y\rangle\in H_g(K(x))$. Consequently
\[
	P(\langle x,\langle b(z),y\rangle\rangle)=\langle a,w\rangle \quad\text{for some}\quad a\in G(\pi_0(x)),\qquad w\in f(\zeta(\pi_{a+1}(x))).
\]
Synchronization gives $\zeta(\pi_{a+1}(x))=z$. Taking the second projection of this output defines the computable solution transformer and gives $w\in f(z)$.
\end{proof}

\begin{proposition}[Local cancellation on Baire domains]\label{prop:local}
Suppose \(H_f\leW H_g\) and the nonempty subspace \(D=\dom(f)\subseteq\B\) is Baire. For any \(\sigma\in\pref(D)\) and any \(p\in\Comp\), there is an extension \(\tau\in\pref(D)\) of \(\sigma\) such that \(\Psi\circ I_p\) is constant on \(D\cap[\tau]\) and \(f\restr(D\cap[\tau])\leW g\). In particular, the union of the relatively open sets \(U\subseteq D\) with \(f\restr U\leW g\) is dense in \(D\).
\end{proposition}

\begin{proof}
Fix witnesses $K,P:\subseteq \B \to \B$ with target spine $\Psi$ and let $E=D\cap[\sigma]$. The space $E$ is nonempty and Baire. For $q\in\mathrm{Comp}$ put
\[
	F_q=\{z\in E:\Psi(I_p(z))=q\}.
\]
The sets $F_q$ are closed in $E$ by continuity, and $E=\bigcup_{q\in\mathrm{Comp}}F_q$ is a countable union. Thus some $F_q$ has nonempty interior in $E$. The cylinder basis gives $\tau\succeq\sigma$ with $\varnothing\ne D\cap[\tau]\subseteq F_q$. Fix $b_0\in G(q)$. On $D\cap[\tau]$, the pair $(I_p,z\mapsto b_0)$ is a computable synchronized lift. \Cref{lem:use-lift} yields $f\upharpoonright(D\cap[\tau])\leq_{\mathrm W}g$. Every nonempty relatively open subset of $D$ contains a nonempty $D\cap[\sigma]$, so it meets the union of the stated patches.
\end{proof}

Say that $f$ is \emph{locally hard on basic relative cylinders} if
\[
	\bigl( \forall\sigma\in\operatorname{pre}(D) \bigr) \quad f\leq_{\mathrm W} f\upharpoonright(D\cap[\sigma]).
\]
If $D$ is nonempty and Baire and $f$ has this property, apply \Cref{prop:local} with $\sigma=\varepsilon$ to obtain
\[
	f\leq_{\mathrm W}f\upharpoonright(D\cap[\tau]) \leq_{\mathrm W}g
\]
from $H_f\leq_{\mathrm W}H_g$. \Cref{prop:normal} gives cancellation in the form of \eqref{eq:question}. In particular the proposition applies to $G_\delta$ domains by \cite[Thms.~2.3-2.4]{LeRouxPauly15}.

\begin{example}[local hardness on Baire space]
Fix a stream $A\in \B$ and let $f(z)=\{A\}$ for every $z\in\mathbb N^{\mathbb N}$. For each $\sigma$ the computable constant query $z\mapsto\sigma\frown 0^\omega$ lies in $[\sigma]$. Its answer $A$ already solves $f(z)$, so this problem is locally hard on every basic cylinder, including when $A$ is noncomputable.
\end{example}

\begin{corollary}[Non-overt singleton domains]\label{cor:singleton}
Let \(A\in\B\) be noncomputable and \(\dom(f)=\{A\}\). Then \(\dom(f)\) is closed, \(G_\delta\), and Polish, and \(f\) satisfies \eqref{eq:question} for every \(g\). No nonempty problem with computably overt domain Weihrauch-reduces to \(f\). In particular the degree of \(f\) has no computably overt-domain representative.
\end{corollary}

\begin{proof}
We have $\{A\}=\bigcap_{n\in\mathbb N}[A\upharpoonright n]$, so $\{A\}$ is closed and $G_\delta$. A singleton is Polish and Baire. Each of its nonempty basic relative cylinders equals $\{A\}$, so $f$ is locally hard there. \Cref{prop:local} and the local-hardness consequence give cancellation for $f$.

Suppose a nonempty problem with computably overt domain $E$ reduces to $f$. Its instance transformer $\Gamma$ satisfies $\Gamma(x)=A$ for all $x\in E$. For input $n$, enumerate $\operatorname{pre}(E)$ and dovetail the finite-oracle simulations $\Gamma^\sigma(n)$ on the enumerated strings. Report the first convergent value with all queries below $|\sigma|$. For any $x\in E$, the computation $\Gamma^x(n)$ uses finitely many positions, so one of the enumerated prefixes of $x$ permits that simulation to converge. Conversely, every accepted $\sigma$ has some extension $x\in E$, and any accepted value is $\Gamma^x(n)=A(n)$. This algorithm would make $A$ computable. An equivalent representative would reduce to $f$ and would have nonempty domain because $f$ has a legal input.
\end{proof}

\begin{example}
Let $A$ be the characteristic function of the ordinary halting set, let $A'(e)=1$ exactly when $\varphi_e^A(e)$ halts, and define the problem with domain $\{A\}$ by $f(A)=\{A'\}$. If an oracle program $M$ computed $A'$ from $A$, compile an oracle program with index $d$ which on input $e$ runs $M$ on $e$ with the same oracle and halts exactly when the returned value is $0$. Then
\[
	A'(d)=1 \iff \varphi_d^A(d)\downarrow \iff A'(d)=0,
\]
a contradiction. Thus $f$ has no computable solution transformer from its input alone. \Cref{cor:singleton} gives cancellation for $f$ and rules out a computably overt representative of its degree.
\end{example}

\begin{proposition}[Independence from the source spine]\label{prop:independent}
Let \(D\ne\varnothing\) and let \(\Psi:X_D\to\Comp\) be computable. Assume \(\Psi(x)=\Psi(y)\) whenever \(x,y\in X_D\) have identical rows \(i>0\). Then there is a computable synchronized lift on \(D\) with constant source spine and constant target index.
\end{proposition}

\begin{proof}
Fix $z_\ast\in D$ and $p_0=0^\omega$. Consider the subspace
\[
	X_0=\{x\in X_D:\pi_0(x)=p_0,\ (\forall a\in G(p_0))\, \bigl( \zeta(\pi_{a+1}(x))=z_\ast \bigr)\}.
\]
A selected row in $X_0$ is given uniquely by its sequence of gap lengths $g\in\mathbb N^{\mathbb N}$ via
\[
	g\longmapsto 0^{g(0)}\frown(z_\ast(0)+1)\frown 0^{g(1)}\frown(z_\ast(1)+1)\frown\cdots .
\]
This is a homeomorphism onto the delayed names of $z_\ast$ with the raw subspace topology. Agreement on finitely many gaps determines a sufficiently long raw prefix, and seeing the first $j$ positive entries determines the first $j$ gaps. Unselected rows range over $\B$. Thus $X_0$ is homeomorphic to a countable product of Baire spaces and is itself Baire. The countably many possible fibres, indexed by $q \in \Comp$, are relatively closed in $X_0$ and cover $X_0$; therefore some fibre at $q\in\mathrm{Comp}$ contains a nonempty patch
\[
	B=\{x\in X_0:(\forall a\in F)\,\tau_a\preceq\pi_{a+1}(x)\}
\]
for a finite set $F$ of labels and finite raw prefixes $\tau_a$. Put $\tau_a=\varepsilon$ for $a\notin F$.

Choose $k$ such that $p_1=0^k\frown(1)\frown 0^\omega$ satisfies $G(p_1)\cap F=\varnothing$. Each label in $F$ is an index of at most one of these pairwise distinct spines. Set $\pi_0(J(z))=p_1$. For $a\in F$ use the row $\tau_a\frown 0^\omega$. For $a\notin F$, at raw coordinate $n$, simulate $\varphi_a(k)$ through stage $n$. If the first halt occurred at a stage $s\leq n$ with value $1$, put $z(n-s)+1$ in that cell. In all other cases put $0$. This defines a computable map $J$ since the finite data $k,F,(\tau_a)_{a\in F}$ are fixed. For $a\in G(p_1)$ we have $a\notin F$ and $\varphi_a(k)=1$. Thus row $a+1$ is a delayed name of $z$. For $a\in G(p_0)$, we have $\pi_{a+1}(J(z))=\tau_a\frown0^\omega$.

Fix $z\in D$ and $t\in\mathbb N$. For $a\in G(p_0)$ take $\sigma_{a,t}=\pi_{a+1}(J(z))\upharpoonright\max\{t,|\tau_a|\}$. Since $B\ne\varnothing$, $\zeta(\tau_a)\preceq z_\ast$, and $\zeta(\sigma_{a,t})=\zeta(\tau_a)$. Complete $\sigma_{a,t}$ to a delayed name $u_{a,t}$ of $z_\ast$ by appending the unreported digits of $\widehat{z_\ast}$. For $a\notin G(p_0)$ put $u_{a,t}=\pi_{a+1}(J(z))$. Let $x_t,y_t$ have these same positive rows $u_{a,t}$ and spines $p_0,p_1$, respectively. Then $x_t\in B$: selected rows decode to $z_\ast$, and all the prescribed prefixes are retained. The sets $G(p_0)$ and $G(p_1)$ are disjoint, so the $p_1$-selected rows of $y_t$ are the corresponding rows of $J(z)$. It follows that
\[
	y_t\in X_D,\quad \Psi(y_t)=\Psi(x_t)=q,\quad y_t\longrightarrow J(z).
\]
The convergence holds because the first $t$ cells of every positive row agree with $J(z)$ and all spines equal $p_1$. By continuity, $\Psi(J(z))=q$. Choose $b_0\in G(q)$ and take $b(z)=b_0$ for all $z\in D$. This gives the claimed lift.
\end{proof}

In particular, if the target spine of a reduction \(H_f\leW H_g\) satisfies \Cref{prop:independent}, then \(f\leW g\) by \Cref{lem:use-lift}.

\section{Finite-dimensional variation on one source spine}
For \(p\in\mathrm{Comp}\), put
\[
	X_D(p):=\{x\in X_D:\pi_0(x)=p\}.
\]
Given a computable map \(\Psi:X_D\to\mathrm{Comp}\) and \(a\in G(p)\), define
\[
\begin{split}
	\Delta_a(p,\Psi):=\bigl\{\Psi(x)-\Psi(y):\
   		&x,y\in X_D(p),\\
   		&\pi_i(x)=\pi_i(y)\text{ for every }i\in\mathbb N\setminus\{a+1\}
  	\bigr\}\subseteq\mathbb Z^{\mathbb N}.
\end{split}
\]
Here \((\Psi(x)-\Psi(y))(n)=\Psi(x)(n)-\Psi(y)(n)\) in \(\mathbb Z\). Write \(V_a(p,\Psi):=\operatorname{span}_{\mathbb Q}\Delta_a(p,\Psi)\), where the span consists of finite rational linear combinations in \(\mathbb Q^{\mathbb N}\).

\begin{theorem}[Finite-dimensional selected-row variation]\label{thm:main}
Let \(D\subseteq\B\) be nonempty and let \(\Psi:X_D\to\Comp\) be computable. Suppose there is a computable spine \(p\) for which
\[
	\dim_{\Q}\operatorname{span}_{\Q}\Delta_a(p,\Psi)<\infty
\]
for every $a \in G(p)$. Then \(\Psi\) has a computable synchronized lift on \(D\) with source spine \(p\). In particular, if \(\Psi\) is the target spine of a reduction \(H_f\leW H_g\) with \(D=\dom(f)\), then \(f\leW g\).
\end{theorem}

\begin{proof}
Fix \(p\) as in the hypothesis, and let \(Y:=\{u\in\operatorname{dom}(\zeta):\zeta(u)\in D\}\). Consider the row space
\[
  \mathcal Y_p:=\prod_{a\in\mathbb N} Y_a,\quad Y_a:=\begin{cases}
       Y \text{ with the discrete topology},&a\in G(p),\\
       \mathbb N^{\mathbb N}\text{ with its usual topology},&a\notin G(p).
	\end{cases}
\]
Each factor is nonempty and completely metrizable. In particular, the discrete metric is complete on \(Y\). Thus \(\mathcal Y_p\) is a Baire space. The assembly map \(A_p:\mathcal Y_p\to X_D(p)\) is given by \(\pi_0(A_p(u))=p\) and \(\pi_{a+1}(A_p(u))=u_a\). It is continuous because the preimage of a raw cylinder imposes finitely many entry constraints in finitely many factors, each open in its factor.

The closed fibres of \(\Psi\circ A_p\), indexed by the countable set \(\mathrm{Comp}\), cover \(\mathcal Y_p\). One has nonempty interior. Choose \(q\in\mathrm{Comp}\), finite sets \(S\subseteq G(p)\) and \(U\subseteq\mathbb N\setminus G(p)\), rows \(u_a^\ast\in Y\) for \(a\in S\), and prefixes \(\tau_a\in\mathbb N^{<\mathbb N}\) for \(a\in U\), such that
\[
	\Psi(A_p(u))=q \quad\text{whenever}\quad (\forall a\in S)\ u_a=u_a^\ast \quad\text{and}\quad (\forall a\in U)\ \tau_a\preceq u_a.
\]
Such a basic product neighbourhood exists by the topologies of the factors.

Define \(J:D\to X_D(p)\) by \(\pi_0(J(z))=p\) and
\[
	\pi_{a+1}(J(z))=
  		\begin{cases}
    		\tau_a{}^\frown 0^\omega,&a\in U,\\
  			\widehat z,&a\notin U .
  		\end{cases}
\]
The finite table for \(U\) and an index for \(p\) make \(J\) computable. Every selected row is \(\widehat z\), so \(J\) is synchronized.

List \(S=\{a_1,\ldots,a_s\}\). For each \(z\in D\) put \(x^0=J(z)\), and obtain \(x^j\) from \(x^{j-1}\) by replacing row \(a_j+1\) by \(u_{a_j}^\ast\), for \(1\le j\le s\). Each \(x^j\) belongs to \(X_D(p)\) because the replacement is in \(Y\). The array \(x^s\) satisfies the neighbourhood constraints, so \(\Psi(x^s)=q\). Therefore
\begin{equation}\label{eq:affine}
  \Psi(J(z))-q=\sum_{j=1}^{s}\bigl(\Psi(x^{j-1})-\Psi(x^j)\bigr) \in V:=\sum_{a\in S}V_a(p,\Psi).
\end{equation}
The empty sum is \(0\). The rows \(u_a^\ast\) are witnesses in this identity. The program for \(J\) uses only \(p\) and the finite table for \(U\).

The space \(V\) is finite-dimensional. If \(V=\{0\}\), an ordinary index for \(q\) serves as \(b(z)\) for every \(z\in D\). Otherwise choose a basis \(v_1,\ldots,v_d\) from \(\bigcup_{a\in S}\Delta_a(p,\Psi)\), a spanning set for \(V\). Each \(v_j\) has a program computing its signed entries, since it is a difference of two computable streams. To choose a finite set of determining coordinates, observe that the vectors
\[
  (v_1(n),\ldots,v_d(n))\in\mathbb Q^d \quad(n\in\mathbb N)
\]
span \(\mathbb Q^d\). A proper span admits a nonzero annihilator \((c_1,\ldots,c_d)\), which would give \(\sum_jc_jv_j=0\). Pick \(n_1,\ldots,n_d\) for which \(B=(v_j(n_i))_{i,j=1}^d\) is invertible.

On input \(z\), compute \(r_i=\Psi(J(z))(n_i)-q(n_i)\) and compute \((c_1,\ldots,c_d)^{\mathsf T}=B^{-1}(r_1,\ldots,r_d)^{\mathsf T}\) using rational arithmetic. By the telescoping identity and invertibility, \(\Psi(J(z))-q=\sum_jc_jv_j\). Insert the coefficients and the fixed programs for \(q,v_1,\ldots,v_d\) into an ordinary program for \(n\mapsto q(n)+\sum_jc_jv_j(n)\). It may check that the result is a natural number before returning it. For \(z\in D\) this check always succeeds, since the result equals \(\Psi(J(z))(n)\). The resulting index \(b(z)\) is computable on \(D\) by effective parameter insertion. Thus \((J,b)\) is the required lift, and the reduction assertion follows by \Cref{lem:use-lift}.
\end{proof}

\begin{remark}
A single row can affect infinitely many target coordinates. For instance, the transformer
\[
	\Psi(x)(n)=\pi_0(x)(n)+\pi_{a+1}(x)(0)
\]
is computable-valued on \(X_D\) and has all its row-\(a+1\) differences in the span of the constant-one stream. The proof also covers the case where each selected row can change only a fixed finite set of coordinates, even if those sets cannot be found uniformly. Only the finitely many rows constrained by the category patch supply constants for the resulting program. The idea of using a controlled decomposition for variation is inspired by the proof of \cite[Thm.~11.4, their sum-of-increments argument there]{HertlingJanicki}.
\end{remark}

\begin{corollary}[Testing variation on unselected rows]\label{cor:transfer}
Let \(D\ne\varnothing\), let \(\Psi:X_D\to\mathrm{Comp}\) be computable, and fix \(p\in\mathrm{Comp}\). For each \(a\in G(p)\), suppose there is \(\sigma_a\preceq p\) such that the following space is finite-dimensional:
\[
\begin{split}
  W_a:=\operatorname{span}_{\mathbb Q}\{\,\Psi(x)-\Psi(y):\
   &x,y\in X_D,\ \pi_0(x)=\pi_0(y),\ \sigma_a\preceq\pi_0(x),\\
   &a\notin G(\pi_0(x)),\
     \pi_i(x)=\pi_i(y)\text{ for }i>0,\ i\ne a+1\,\}.
\end{split}
\]
Then \(V_a(p,\Psi)\subseteq W_a\) for every \(a\in G(p)\). In particular, the hypothesis of \Cref{thm:main} holds at \(p\).
\end{corollary}

\begin{proof}
Fix \(a\in G(p)\) and \(r=\Psi(x)-\Psi(y)\in\Delta_a(p,\Psi)\). For \(m\in\mathbb N\), retain the finite oracle transcripts for \(\Psi(x)(n)\) and \(\Psi(y)(n)\) at each \(n<m\). Let \(\rho\preceq p\) extend \(\sigma_a\) and cover all queried spine coordinates. Let \(F\) consist of \(a\) and every label of a queried positive row. There is a computable \(p'\succeq\rho\) with \(G(p')\cap F=\varnothing\), since there are infinitely many computable extensions of \(\rho\) and each member of \(F\) indexes at most one of them.

Choose \(z_\ast\in D\). Construct arrays \(x',y'\) with spine \(p'\) and every \(p'\)-selected row equal to \(\widehat z_\ast\). Every queried positive row is unselected on \(p'\). Copy the queried entries from \(x,y\) into \(x',y'\), respectively. For a queried entry outside row \(a+1\), copy its common value into both arrays even if only one transcript queried it. Put $0$ in the remaining unselected entries. Then \(x',y'\in X_D\), they agree outside row \(a+1\), and they reproduce both transcripts. Consequently, for each \(m\) there is \(r_m\in W_a\) with \(r_m\upharpoonright m=r\upharpoonright m\).

The coordinate argument of \Cref{thm:main} gives a finite set \(F_0\) such that restriction to \(F_0\) is injective on \(W_a\). Choose \(m_0\) with \(F_0\subseteq\{0,\ldots,m_0-1\}\). For \(m\ge m_0\) the restrictions of \(r_m\) and \(r_{m_0}\) to \(F_0\) coincide, so \(r_m=r_{m_0}\). For every \(n\), take \(m\ge m_0\) with \(n<m\). This gives \(r(n)=r_m(n)=r_{m_0}(n)\). Hence \(r\in W_a\). Taking rational spans proves the inclusion.
\end{proof}

\begin{corollary}[Finite but input-dependent positions]\label{cor:count}
Suppose \(H_f\leW H_g\), with target spine \(\Psi\), and fix \(p\in\Comp\). Let
\[
    \supp(r) := \{n\in \N : r(n) \neq 0\}
\]
for $r \in \mathbb Z^\N$. Assume that
\[
    \bigl( \forall a\in G(p) \bigr) \, \bigl( \exists m_a \in \N \bigr) \, \bigl( \forall r \in \Delta_a(p,\Psi)\bigr) \, \bigl( |\supp(r)| \leq m_a \bigr).
\]
Then for some \(M\in\N\) there is a reduction \(f\leW g\star\LPO^{M}\). Here \(\LPO(u)\) returns \(0\) if \(u=0^\omega\) and \(1\) otherwise, and \(\LPO^{M}\) makes \(M\) such tests in parallel. (For \(M=0\) take the computable problem with a fixed answer on every input.)
\end{corollary}

\begin{proof}
Use the same patch, \(q\), and \(J\) as in \Cref{thm:main}. The successive row replacements bound the number of discrepancies between \(\Psi(J(z))\) and \(q\) by $M=\sum_{a\in S} m_a$. Let \(r=\Psi(J(z))\). For each \(j=1,\ldots,M\), apply \(\LPO\) to the computable-in-\(z\) sequence whose \(t\)-th digit is \(1\) if \(r\restr t\) and \(q\restr t\) have at least \(j\) discrepancies, and \(0\) otherwise. These answers give the exact total. Search until that many discrepancies have been listed, and compile a program for \(q\) with those finitely many values replaced. Use this index to query \(g\) as in \Cref{lem:use-lift}. \Cref{lem:seq} gives the stated order of the calls.
\end{proof}

\begin{example}[Moving single-coordinate change]
Fix \(D\ne\varnothing\), \(p\in\mathrm{Comp}\), and \(a\in G(p)\). For \(x\in X_D\), let \(k_x\) be the position of the first positive entry in row \(a+1\), when it exists. Set \(\Psi(x)=e_{k_x}\) if \(k_x\) exists and \(\Psi(x)=0^\omega\) otherwise, where \(e_k(n)=\mathbf 1_{\{k\}}(n)\). For each \(n\), computing \(\Psi(x)(n)\) uses only entries \(0,\ldots,n\) of this row. On \(X_D(p)\), replacing row \(a+1\) can create a difference with at most two nonzero coordinates. For any \(k\), the row \((0^k)^\frown\widehat z_\ast\), with \(z_\ast\in D\), has its first positive entry at \(k\). Holding all other rows fixed realizes \(e_k-e_0\) for each \(k>0\). This family is linearly independent by evaluation at the positive coordinates. Thus the support-size requirement in \Cref{cor:count} can hold at \(p\) while the finite-dimensional hypothesis of \Cref{thm:main} fails there.
\end{example}

\section{A negative answer to the unrestricted cancellation question}\label{sec:negative}

We show now that there exist problems \(f,g\) with \(f\star G\leW g\star G\) and \(f\not\leW g\). The source domain in the counterexample is countable, closed, and discrete, which will be validated in the following theorem.

\begin{theorem}\label{thm:equivalence}
The following statements are equivalent.
	\begin{enumerate}
		\item Right cancellation \eqref{eq:question} holds for all problems \(f,g\).
		\item For every nonempty \(D\subseteq\B\) and every computable \(\Psi:X_D\to\Comp\), there is a computable synchronized lift on \(D\).
		\item (2) holds for every nonempty countable closed discrete \(D\subseteq\B\). Here a subspace is discrete if each of its singleton subsets is relatively open.
	\end{enumerate}
\end{theorem}

\begin{proof}
(2) implies (1) by the helper normal form and \Cref{lem:use-lift}. The case \(\dom(f)=\varnothing\) is vacuous. (2) immediately implies (3).
	
To prove that (3) implies (2), suppose that (2) doesn't hold for \(D,\Psi\). Let \(T\) be the total computable map on raw arrays that preserves the spine and replaces the first positive entry in each row \(i>0\), if it exists, by $0$, leaving all subsequent entries unchanged. On a delayed name it deletes the first decoded digit. For each \(i\), let \((J_i,b_i)\) be the \(i\)-th candidate pair of partial computable maps of the types in \Cref{def:lift}, enumerating all such program pairs. Choose \(z_i\in D\) where the candidate
\[
	z\longmapsto T(J_i((i)\concat z)),\quad z\longmapsto b_i((i)\concat z)
\]
fails to be a lift for \(\Psi\). Such a point exists since there is no lift on \(D\). Put \(D'=\{(i)\concat z_i:i\in\N\}\). Each cylinder \([(i)]\) contains exactly one point of \(D'\), so \(D'\) is closed and discrete. The map \(T\) sends \(X_{D'}\) to \(X_D\) and preserves the spine. A lift \((J_i,b_i)\) for \(\Psi\circ T\) on \(D'\) would therefore give the displayed candidate a valid value and index at \(z_i\), a contradiction. Hence (3) implies (2).
	
It remains to prove that (1) implies (3). In fact, let \(D\) be any nonempty countable set and let \(\Psi:X_D\to\Comp\) be computable. List the elements of \(D\) without repetition as \((z_i)_{i\in I}\), where \(I\) is either a finite initial segment of \(\N\) or all of \(\N\). Let \(d_*\in\B\) encode the countable family \((z_i)_{i\in I}\) by rows, with $0$s in any unused rows. Each \(z_i\) is computable from \(d_*\). Choose binary streams \(r_i\), \(i\in I\), with
\begin{equation}\label{eq:markers}
	r_i\not{\leq}_{\rm T}\pair{d_*}{r_j}
\end{equation}
for $i \ne j$. For completeness, in the product \((2^\N)^I\) consider one oracle program that purports to compute \(r_i\) from \(\pair{d_*}{r_j}\), with \(i\ne j\), where \(2^\N=\{0,1\}^{\N}\). In any basic product cylinder choose an unfixed coordinate \(n\) of \(r_i\). If no extension of the constraints on \(r_j\) makes the computation at \(n\) halt, the equation already fails throughout the cylinder. Otherwise retain a finite halting transcript by further fixing \(r_j\), and choose \(r_i(n)\) different from the returned value. Thus the complement of each proposed equation contains a dense open set. The product is completely metrizable, so Baire category gives streams avoiding all the countably many equations. This proves \eqref{eq:markers}.
	
Define \(f(z_i)=\{r_i\}\), and define \(g\) on exactly the pairs \(\pair{b}{x}\) with \(x\in X_D\) and \(\varphi_b=\Psi(x)\), setting \(g(\pair{b}{x})=H_f(x)\). Let \(h\) on \(X_D\) return all pairs \(\pair{b}{x}\) such that \(\varphi_b=\Psi(x)\). Then \(h\leW G\): query \(G\) on \(\Psi(x)\) and pair the resulting index with the original \(x\). Every \(h\)-answer is a legal \(g\)-input, and the robust composition satisfies \(g\circ h=H_f\). Hence \(f\star G\eqW H_f\leW g\star G\). Under (1) we have \(f\leW g\).
	
Fix a reduction witnessing \(f\leW g\), and write the computed \(g\)-instance on \(z_i\) as \(\pair{b_i'}{x_i}\). Legality gives \(x_i\in X_D\) and \(\varphi_{b_i'}=\Psi(x_i)\). If a selected row of \(x_i\) decodes to \(z_j\), its label \(a\) and the solution \(r_j\) give a permissible \(g\)-answer \(\pair{a}{r_j}\). The solution transformer must then compute \(r_i\) from \(z_i,a,r_j\). Since \(a\) is a natural number and \(z_i\leT d_*\), this contradicts \eqref{eq:markers} if \(j\ne i\). Thus every selected row decodes to \(z_i\). The computable projections of the instance transformer supply the required functions \(J(z_i)=x_i\) and \(b(z_i)=b_i'\).
\end{proof}

This theorem will be central for the counterexample later as (2) turns the algebraic cancellation question \eqref{eq:question} into a uniform index-selection problem.

\subsection{Input classes and voting rows}

Write \(2^\N=\{0,1\}^{\N}\), let \(\oplus\) denote even-odd interleaving of streams, and put \(p_x=\pi_0(x)\) and \(R_a(x)=\pi_{a+1}(x)\) for a raw array \(x\). We use \(\zeta\) on a finite raw prefix to mean its finite decoded word, obtained by deleting $0$s and subtracting one from the remaining entries. Number the decoded digits starting at $0$. Fix a computable enumeration \((J_i,b_i)_{i\in\N}\) of all pairs of oracle programs of the types in \Cref{def:lift}. We identify the programs with the partial maps they compute. In particular the simulation of \(b_i\) returns a natural number if it halts.

\begin{definition}[Tagged input classes]\label{def:tagged-inputs}
Let
\[
	M=\{m\in 2^{\mathbb N}: \bigl( \forall N,L \in \N \bigr)\, \bigl( N<L\Longrightarrow m(N)m(L)=0 \bigr) \}
\]
and let
\[
	V=\{w\in 2^{\mathbb N}:\bigl( \forall a,j\in\mathbb N \bigr)\, \bigl( \varphi_a\text{ is total}\ \Longrightarrow\ w(\langle a,j\rangle)=1 \bigr)\}.
\]
For $i\in\mathbb N$, put
\[
	W_i=\{(i)\frown(m\oplus w):m\in M,\ w\in V\}, \quad W=\bigcup_{i\in\mathbb N} W_i.
\]
We call $m$ the \textit{marker track} and $w$ the \textit{vote track}. With coordinates numbered from $0$, $z=(i)\frown(m\oplus w)$ satisfies
\[
	z(0)=i,\quad z(2N+1)=m(N),\quad z(2\langle a,j\rangle+2)=w(\langle a,j\rangle).
\]
\end{definition}

Each \(W_i\) is compact: the marker restriction and each prescribed vote are closed conditions on the product of two Cantor spaces. The totality predicate in the definition specifies the domain. The oracle program constructed below performs only bounded simulations and finite tests of raw cells.

\begin{example}[A marker and a zero vote]
Let $a$ index the nowhere-defined program and set
\[
	m(N)=\mathbf{1}_{\{2\}}(N),\quad
 	w(k)=1-\mathbf{1}_{\{\langle a,0\rangle\}}(k),\quad
 	z=(3)\frown(m\oplus w).
\]
Then $z\in W_3$. Its tag is at position $0$, its marker is at position $5$, and its zero vote is at position $2\langle a,0\rangle+2$. A zero vote at $\langle a',0\rangle$ for an index $a'$ of the constant-zero program would violate the defining condition of $V$.
\end{example}

\begin{definition}[Voting labels]\label{def:voting-labels}
Fix an effective simulation convention in which the first halting stage is a natural number \(s\), and the bounded simulation through stage \(n\) detects it precisely when \(s\le n\). For \(a,j,h,d\in\N\), choose an index \(v=v(a,j,h,d)\), computably in the parameters, for the following ordinary program on input \(n\).
\begin{enumerate}
	\item Simulate \(\varphi_d(v)\) through stage \(n\). If no halt is detected, or if the first halt is at stage \(n\), compute \(\varphi_h(n)\).
	\item If the first halt is at a stage \(s<n\), wait for all \(\varphi_a(0),\ldots,\varphi_a(n)\) to converge, and return \(\varphi_a(n)\).
\end{enumerate}
The parameterized recursion theorem \cite[Thm.~1.2]{Terwijn18} provides these indices. To see the uniformity directly, let \(u\) encode the four parameters and let \(F(u,v)\) compile the displayed program with proposed self-index \(v\). Let \(S(t,x,u)\) insert \(x,u\) into a ternary ordinary program of index \(t\). Take \(t_0\) to index the partial function
\[
	(x,u,n)\longmapsto \varphi_{F(u,S(x,x,u))}(n).
\]
Then \(v(u)=S(t_0,t_0,u)\) has \(\varphi_{v(u)}=\varphi_{F(u,v(u))}\), as required.
	
At spine \(p\), the tuple \((a,j,h,d)\) \emph{qualifies} when \(\varphi_d(v)\) halts at stage \(s\) and
\[
	\varphi_h(k)\downarrow=p(k)\qquad(0\le k\le s).
\]
Once this is verified, the decoded digit in row \(R_v\) at position \(2\pair{a}{j}+2\) reports the value of \(w(\pair{a}{j})\) in the format of \Cref{def:tagged-inputs}. A report equal to \(1\) gives support to candidate \(a\). Any other report vetoes \(a\) and a missing digit gives no report. We also discard \(a\) if a computation \(\varphi_a(k)\downarrow\ne p(k)\) is observed.
\end{definition}

All the evidence in this definition is detectable by finite computations. At stage \(t\) use a fixed effective enumeration of the tuples and examine its first \(t+1\) entries, with simulations bounded through stage \(t\) and with at most the first \(t+1\) raw cells of each inspected row. For the qualification test allow only \(k\le t\) and check the entire required prelude. For the spine disagreement test examine \(a,k\le t\) using the same simulation bound. These searches exhaust the possible finite evidence. At each stage the least \emph{eligible} candidate is the least \(a\le t\) with observed support, without an observed veto or disagreement. If no such \(a\) exists the candidate is left undefined at that stage.

For the following denote
\[
    \ell(a,j) = 2\langle a,j \rangle +2, \quad \sigma^a_t(x)=\zeta (R_a(x)\upharpoonright (t+1)),
\]
and let $S_t(x),\, V_t(x),\,B_t(x)$ be the sets of candidate labels for which the stage-$t$ search has found support, a veto, or a spine disagreement respectively. Then we set
\[
    A_t(x)=\{a\leq t \mid a \in S_t(x) \setminus (V_t(x) \cup B_t(x))\},\quad a_t(x)=\min A_t(x),
\]
whenever $A_t(x)$ is nonempty. It is easy to see that each of the sets $S_t(x),V_t(x),B_t(x)$ increases with $t$ by the nested search bounds.

As our counterexample is a bit technical, we give here intuition for the main idea. The situation is the following: Suppose an array $x$ has a header $p$ (the spine), and one row $R_a(x)$ for each program number $a$. Row $a$ is selected exactly when program $a$ computes the entire header $p$. A selected row must decode to a legal input for $f$. Unselected rows can contain arbitrary data. Now, a proposed synchronized lift takes $z$ and tries to (i) build an array $J(z)$ in which \textit{every selected row} decodes to $z$; (ii) return a program number $b(z)$ that computes $\Psi(J(z))$. The lift may choose the header, the row contents, and the delays. \Cref{lem:voter-behavior} gives a way to find a usable row despite that ''freedom''. \Cref{lem:tag-failure} uses that row to defeat the proposed program number. \Cref{thm:negative} turns this obstruction into the failure of the right cancellation in \eqref{eq:question}.

The reader might ask now: But how can a row expose a partial program in that way? Imagine trying to identify a program that computes $p$. If the program $a$ prints a wrong digit, one can cross it off as soon as one sees the disagreement. If $a$ gets stuck forever, waiting gives no finite event that tells you to cross it off. The votes supply exactly that missing event. Now a legal decoded input can place a $0$ vote against $a$ only if $a$ is partial. It may leave the vote at $1$ when $a$ is partial. A $0$ is therefore useful evidence \textit{when it comes from a selected row}. The difficulty is that the transformer cannot simply test which rows are selected (because this operation is undecidable). This leads to the idea of a self-referential voting row, using the parameterized recursion theorem.

\begin{lemma}[Eventual candidate and forced vetoes]\label{lem:voter-behavior}
Let $x\in X_W$ and put $p=p_x$.
\begin{enumerate}
\item Every $a\in G(p)$ belongs to $A_t(x)$ for all sufficiently large $t$. There are $T$ and $a_\infty$ with $a_t(x)=a_\infty$ for all $t\ge T$.
\item Suppose $x$ is ordinarily computable and $\zeta(R_v(x))=z=(i)\frown(m\oplus w)\in W$ for every $v\in G(p)$. Then for all $a,j$ with $w(\langle a,j\rangle)=0$, there is a qualifying tuple $(a,j,h,d)$ reporting $0$, and $a\in V_t(x)$ for all sufficiently large $t$.
\end{enumerate}
\end{lemma}

\begin{proof}
Fix $a\in G(p)$. For any qualifying tuple $(a,j,h,d)$ with label $v$ and first halting stage $s$, we have
\[
	\varphi_v(n)=\begin{cases}
   \varphi_h(n)=p(n), & n\le s,\\
   \varphi_a(n)=p(n), & n>s.
\end{cases}
\]
The second line is defined because $\varphi_a$ is total. Hence $v\in G(p)$ and $\zeta(R_v(x))\in W$. In every such decoded row the vote at $\langle a,j\rangle$ equals $1$, by totality of $\varphi_a$. Consequently $a\notin V_t(x)$ for every $t$, and $a\notin B_t(x)$ because $\varphi_a=p$. To find a support report, take $j=0$, choose $h\in G(p)$, and take $d$ to index an immediately halting program. The tuple qualifies, and its selected row contains the required digit. Thus $a\in S_t(x)$ for all sufficiently large $t$, and eventually $a\le t$ as well. This proves eventual permanent eligibility.

Let $a_0=\min G(p)$, which exists because $p\in\mathrm{Comp}$. Take $T_0$ such that $a_0\in A_t(x)$ for all $t\ge T_0$. For each $a\le a_0$, the three indicators of membership in $S_t(x)$, $V_t(x)$, and $B_t(x)$ are nondecreasing binary sequences and therefore stabilize. There is a single $T\ge T_0$ beyond all these finitely many stabilization stages. For $t\ge T$, $a_t(x)\le a_0$, and the set $A_t(x)\cap\{0,\ldots,a_0\}$ is fixed and nonempty. Its least member is the same $a_\infty$ for all $t\ge T$.

For the second assertion, fix $a,j$ with $w(\langle a,j\rangle)=0$ and choose $h\in G(p)$. Since $x$ has an ordinary program index, there is an ordinary program $d$ which, on input $v$, computes the finite words $\zeta(R_v(x)\upharpoonright L)$ for increasing $L$ and halts when the digit at position $\ell(a,j)$ is present and equals $0$. Let $v=v(a,j,h,d)$. If $\varphi_d(v)$ diverged, then $\varphi_v=\varphi_h=p$ by the voting program. Thus $v\in G(p)$ and $\zeta(R_v(x))=z$ by hypothesis. As $z(\ell(a,j))=0$, a finite raw prefix reveals this $0$, forcing $\varphi_d(v)$ to halt. It follows that $\varphi_d(v)\downarrow_s$ for some $s$. Then $\varphi_h(k)=p(k)$ for all $k\le s$, so the tuple qualifies. The finite raw prefix that caused $\varphi_d(v)$ to halt witnesses its zero report. By the stage rule, $a\in V_t(x)$ from some stage onward.
\end{proof}

\begin{figure}[!htbp]
  \centering
  \includegraphics[width=0.96\textwidth]{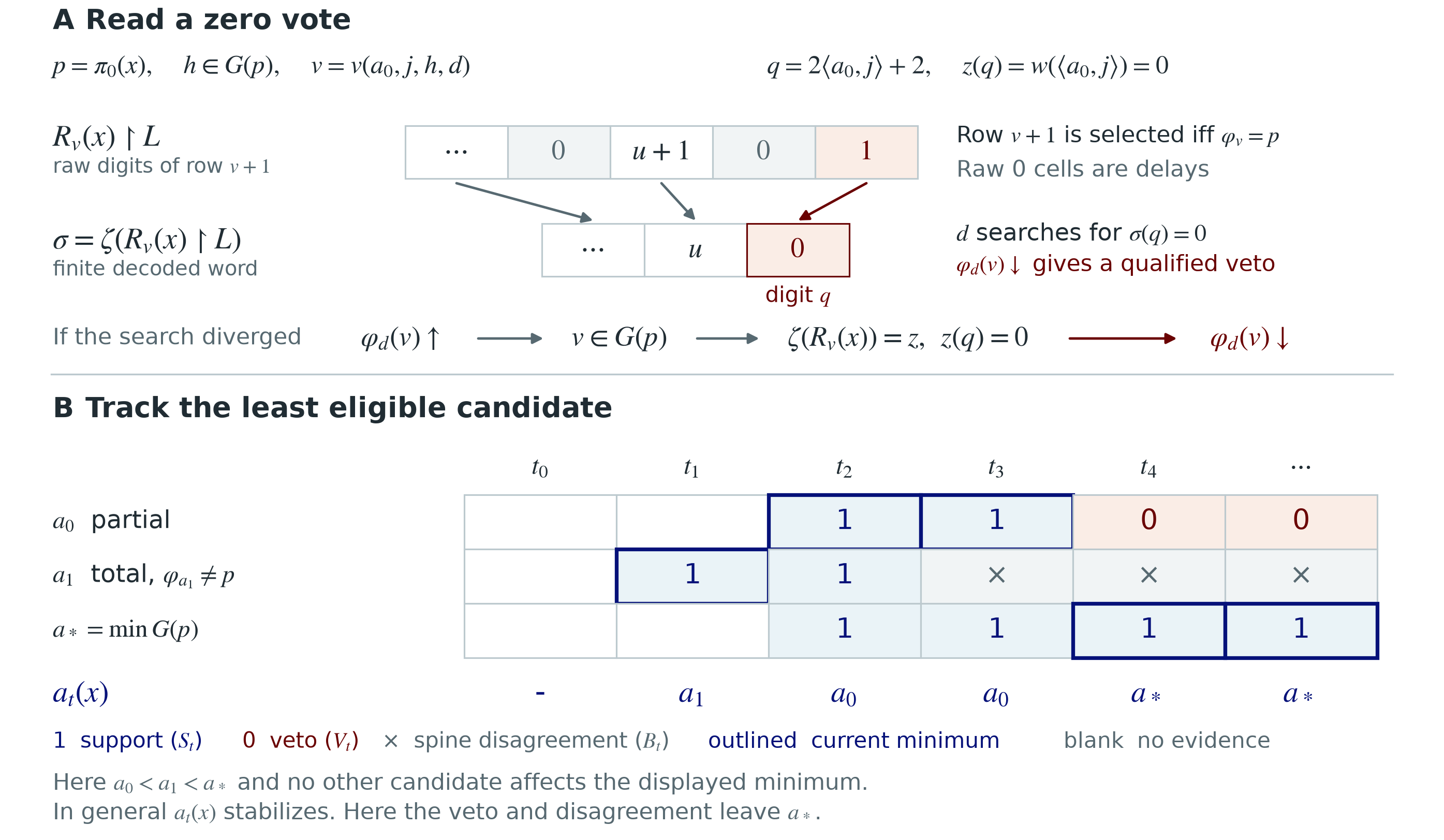}
  \caption{Core idea of \Cref{lem:voter-behavior}: A computable $x\in X_W$ whose selected rows all decode to $z \in W$.}
  \label{fig:evt-cand-vetoes}
\end{figure}

\newpage
\begin{example}[A forced veto on a computable array]
Take the tagged point $z\in W_3$ above, with its sole zero vote at $\langle a,0\rangle$ for the nowhere-defined program $a$. Make an ordinarily computable array $x$ with spine $0^\omega$ and every positive row equal to $\widehat z$. Use $j=0$, take $h$ to be an index of $0^\omega$, and let $d$ on input $v$ search $R_v(x)$ for the $0$ at decoded position $\ell(a,0)$. The canonical name satisfies $\widehat z(\ell(a,0))=1$, so this search halts after a finite scan in every row. At the resulting $v=v(a,0,h,d)$, the tuple qualifies and the displayed raw $1$ decodes as the vote $0$. Since the branch after the halting stage waits for $\varphi_a(0)$ to halt, $v$ is unselected. The report puts $a$ in $V_t(x)$ for every sufficiently large $t$.
\end{example}

\subsection{Diagonalization against every synchronized lift}

We use the following transformer \(\Psi\) on raw arrays. To compute \(\Psi(x)(t)\), find the least eligible candidate at stage \(t\). If one exists, decode the first \(t+1\) raw cells of its \emph{main row} \(R_a(x)\), the row indexed by the candidate \(a\) itself. Interpret the first decoded digit as a tag \(i\) and the even positions after that tag as marker positions, as in the interleaving in \Cref{def:tagged-inputs}. If the decoded prefix contains a marker, use the first marker position \(N\) at which the digit on the marker track equals \(1\). Simulate \(b_i\) for at most \(t\) steps with the decoded prefix as a finite oracle, discarding the simulation at this stage if it queries beyond that prefix. If this returns a number \(c\), and the simulation of \(\varphi_c(N)\) through stage \(t\) returns \(0\), set \(\Psi(x)(t)=1\). In all other cases set \(\Psi(x)(t)=0\).

This defines a total computable map on raw arrays. On any \(x\in X_W\) the main row eventually stays fixed by \Cref{lem:voter-behavior}. After it stays fixed, the decoded prefixes are nested. Once the tag and the first marker are seen they cannot change. Any successful finite-oracle computation of \(b_i\) on these prefixes, and any observed convergence of \(\varphi_c(N)\), also persist. These facts apply even to a finite or malformed unselected row. Thus every \(\Psi(x)\), \(x\in X_W\), is an eventually constant binary stream. In particular \(\Psi(X_W)\subseteq\Comp\).

The idea of the next needed lemma for validating the counterexample has the following purpose: it makes the proposed program disagree with its own prediction. How? Fix one proposed lift $(J_i,b_i)$ and suppose it works on every input with tag $i$. The proof of \Cref{lem:tag-failure} first locks in the program number, then makes the transformer contradict that program. So the way to prove this is (i) get a program number before ''revealing'' the diagonal test; (ii) find room to ''control'' the ''winning'' row; (iii) use ''fresh'' votes to force the correct row; (iv) flip the predicted tail. This way the program $c$ has tail $\ell$, while $\Psi(J_i(z))$ has tail $1-\ell$. They cannot be the same stream. The marker was therefore placed late enough to keep the program number fixed, and the votes made sure the transformer eventually read that marker from the right row.

\begin{lemma}[Failure on each tagged class]\label{lem:tag-failure}
For each \(i\in\mathbb N\) there is \(z\in W_i\) at which the pair \((J_i,b_i)\) fails a synchronized-lift condition for \(\Psi:X_W\to\mathrm{Comp}\).
\end{lemma}

\begin{proof}
Fix \(i\) and suppose that for every \(z\in W_i\), the pair \((J_i(z),b_i(z))\) is defined and satisfies the lift conditions for \(\Psi\) with helper domain \(X_W\). Take
\[
	z^0=(i)\frown(0^\omega\oplus1^\omega),\quad c=b_i(z^0).
\]
The asserted index equation at \(z^0\) gives \(\varphi_c=\Psi(J_i(z^0))\). Choose \(L\in\mathbb N\) and \(\ell\in\{0,1\}\) such that \(\varphi_c(n)=\ell\) for every \(n\ge L\). Let \(Q\) be the finite set of coordinates queried in the computation of \(b_i(z^0)\). Choose \(N\ge L\) with \(2N+1\notin Q\). Put
\[
	K=\{z\in W_i:z(2N+1)=1 \text{ and }(\forall k\in Q)\ z(k)=z^0(k)\}.
\]
This set contains the stream obtained from \(z^0\) by changing only coordinate \(2N+1\) to \(1\). It is closed in \(W_i\) and compact. For any \(z\in K\), the computation of \(b_i(z)\) follows the same finite oracle transcript as on \(z^0\). Consequently
\[
	(\forall z\in K)\ b_i(z)=c, \quad \varphi_c(N)=\ell .
\]

Consider the continuous map \(z\mapsto\pi_0(J_i(z))\) on \(K\). Its values lie in the countable set \(\mathrm{Comp}\). Since \(K\) is nonempty and Baire and each point fibre is closed, some fibre has nonempty interior in \(K\). There are therefore \(p\in\mathrm{Comp}\) and a finite string \(\tau\) such that
\[
	\varnothing\ne K\cap[\tau] \subseteq\{z\in K:\pi_0(J_i(z))=p\}.
\]
Put \(a_* =\min G(p)\). The vote positions in \(Q\) and the vote positions below \(|\tau|\) together prescribe finitely many vote digits. For every \(a<a_*\) with \(\varphi_a\) partial, choose \(j_a\) such that \(2\langle a,j_a\rangle+2\) is outside \(Q\) and is at least \(|\tau|\). Such \(j_a\) exist because the pairing is injective.

Define \(z=(i)\frown(m\oplus w)\) by taking \(m\) to be the marker at \(N\), keeping all the prescribed vote digits, setting
\[
	w(\langle a,j_a\rangle)=0 \quad(a<a_*,\ \varphi_a\text{ partial}),
\]
and setting all other vote digits to \(1\). The marker agrees with the marker digits prescribed by \(K\cap[\tau]\), since every point in that nonempty set has the marker at \(N\). Every prescribed vote of $0$ refers to a partial program, as witnessed by any point of \(K\cap[\tau]\). The new $0$s also refer to partial programs. Therefore \(z\in K\cap[\tau]\). This \(z\) is ordinarily computable: an ordinary program can store its tag, marker position, and finite list of zero vote coordinates.

Set \(x=J_i(z)\). The array \(x\) is ordinarily computable, has spine \(p\), and satisfies \(\zeta(R_a(x))=z\) for every \(a\in G(p)\). For each \(a<a_*\), either \(\varphi_a\) is partial and the chosen $0$ vote produces a veto by \Cref{lem:voter-behavior}(2), or \(\varphi_a\) is total and \(\varphi_a\ne p\), in which case the finite disagreement test eventually discards it. By \Cref{lem:voter-behavior}(1), \(a_*\) is eventually permanently eligible. It follows that
\[
	(\exists T)(\forall t\ge T)\quad a_t(x)=a_* .
\]
The words \(\sigma_t^{a_*}(x)\) exhaust \(z\). At every sufficiently large stage they show the tag \(i\) and marker at \(N\), and permit the terminating transcript for \(b_i(z)=c\). The bounded computation of \(\varphi_c(N)\) also eventually returns its value \(\ell\). If \(\ell=0\), the test defining \(\Psi\) then gives output \(1\) at all sufficiently large stages. If \(\ell=1\), that same deterministic computation cannot return \(0\), so the output is \(0\) at all such stages. Hence
\[
	\Psi(x)(t)=1-\ell\qquad\text{for every sufficiently large }t .
\]
Since \(\varphi_c\) has tail value \(\ell\) and \(b_i(z)=c\), this contradicts the index equation at \(z\).
\end{proof}

\begin{figure}[!htbp]
  \centering
  \includegraphics[width=0.96\textwidth]{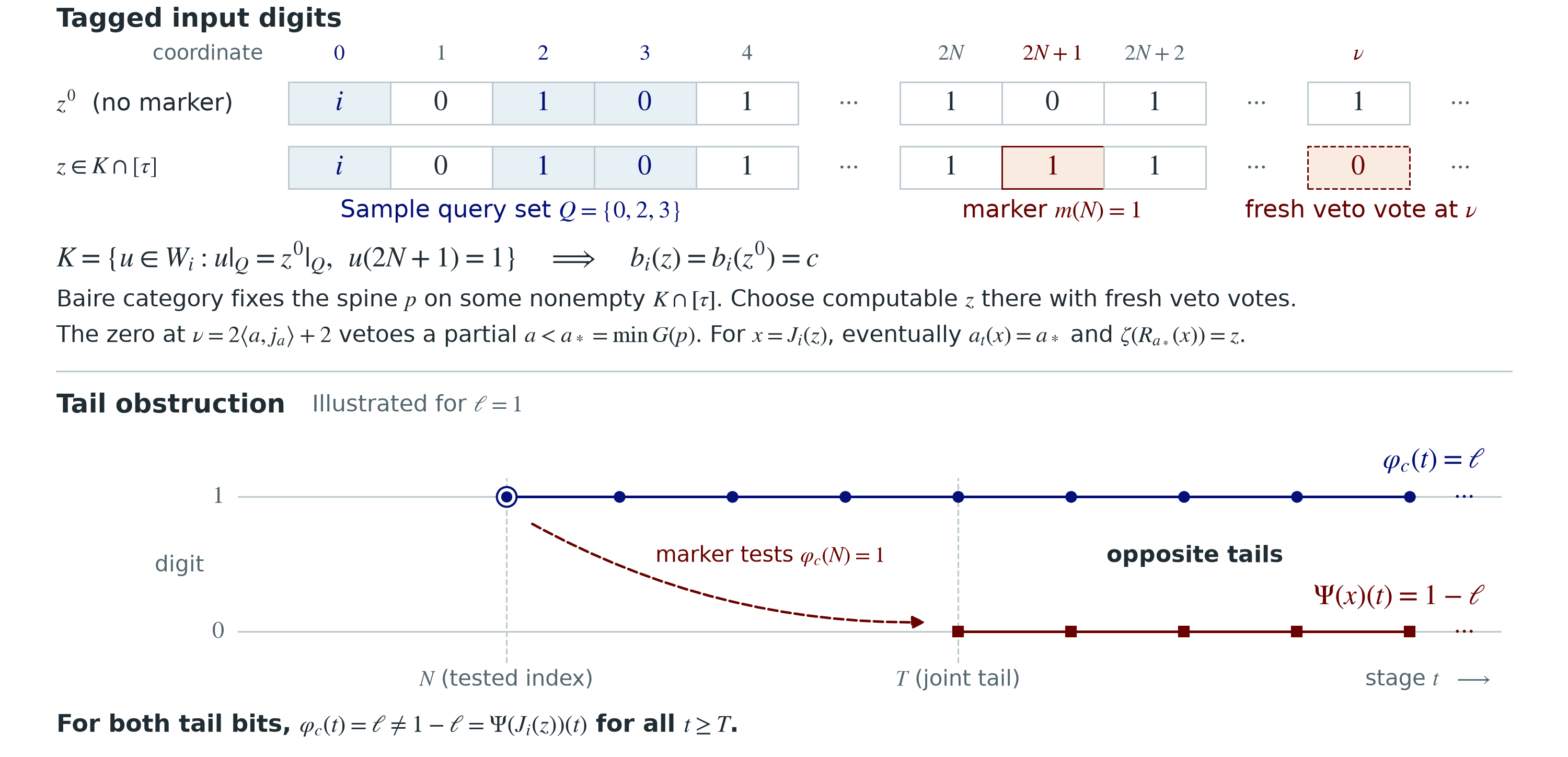}
  \caption{Core idea of \Cref{lem:tag-failure}: Indirect proof under assumption that $(J_i,b_i)$ is a synchronized lift on $W_i$.}
  \label{fig:tag-failure}
\end{figure}
\newpage

\begin{theorem}[Failure of unrestricted right cancellation]\label{thm:negative}
There is a countably infinite closed discrete set \(D\subseteq\mathbb N^{\mathbb N}\) and a total computable map \(\Psi:\mathbb N^{\mathbb N}\to\mathbb N^{\mathbb N}\) such that \(\Psi(x)\) is eventually constant and binary for each \(x\in X_D\), and \(\Psi\upharpoonright X_D\) has no computable synchronized lift on \(D\). Consequently there are problems \(f,g: \subseteq\B \rightrightarrows \B \), with \(\operatorname{dom}(f)=D\), such that
\[
	f\star G\leq_{\mathrm W}g\star G \quad\text{and}\quad f\not\leq_{\mathrm W}g .
\]
\end{theorem}

\begin{proof}
For each \(i\), choose a witness \(z_i\in W_i\) to the failure of \((J_i,b_i)\) in \Cref{lem:tag-failure}. Let \(D=\{z_i:i\in\mathbb N\}\). Since \(D\cap[(i)]=\{z_i\}\), the set \(D\) is countably infinite and discrete. For \(u\notin D\), let \(i=u(0)\). There is some \(k\in \mathbb N_+\) with \(u(k)\ne z_i(k)\), so \([u\upharpoonright(k+1)]\cap D=\varnothing\). Thus \(D\) is closed.

Since \(D\subseteq W\), the helper domains satisfy \(X_D\subseteq X_W\). The same total transformer consequently takes eventually constant binary values on \(X_D\). If it had a computable synchronized lift on \(D\), some pair \((J_i,b_i)\) from the enumeration would witness it. At \(z_i\), this would give
\[
\begin{gathered}
J_i(z_i)\in X_D\subseteq X_W,\quad \varphi_{b_i(z_i)}=\Psi(J_i(z_i)),\\
(\forall a\in G(\pi_0(J_i(z_i))))\quad \zeta(R_a(J_i(z_i)))=z_i .
\end{gathered}
\]
These are precisely the lift conditions at the point where \Cref{lem:tag-failure} chose \(z_i\) so that they fail.

Apply the countable-domain construction from the proof of \Cref{thm:equivalence} to \(D\) and \(\Psi\upharpoonright X_D\). It gives \(f,g\), with \(\operatorname{dom}(f)=D\), such that \(f\star G\leq_{\mathrm W} g\star G\), and a reduction \(f\leq_{\mathrm W} g\) would yield a computable synchronized lift on \(D\). Since no such lift exists, \(f\not\leq_{\mathrm W} g\).
\end{proof}

\begin{example}[The finite-dimensional hypothesis is additional]\label{ex:FDHadditional}
Let \(D\ne\varnothing\). For a raw array \(x\), write \(c_x(\langle b,k\rangle)=\pi_{b+1}(x)(k)\) for its positive-row cells in the order given by the pairing. Define
\[
\begin{aligned}
  m_x(n)&=\mathbf 1[\,c_x(n)>0\ \text{and}\ c_x(j)=0\text{ for every }j<n\,],\\
  \Psi(x)(2n)&=\pi_0(x)(n),\\
  \Psi(x)(2n+1)&=m_x(n).
\end{aligned}
\]
Each target digit uses finitely many raw entries, so \(\Psi\) is a total computable map on raw arrays. Each \(m_x\) is $0$ or has precisely one \(1\). Hence \(\Psi(x)\in\mathrm{Comp}\) for \(x\in X_D\), since the spine is computable and \(m_x\) has a finite description.

Fix \(p\in\mathrm{Comp}\), \(a\in G(p)\), and \(z_\ast\in D\). For any two distinct \(k_0,k_1\), put \(n_j=\langle a,k_j\rangle\) for \(j=0,1\) and \(M=\max(n_0,n_1)\). For each row label \(b\), choose \(L_b\) larger than every \(k\) with \(\langle b,k\rangle\le M\), taking \(L_b=0\) if there is no such \(k\). For two arrays \(x^0,x^1\), use the common spine \(p\) and the common rows
\[
  \pi_{b+1}(x^j)=
  \begin{cases}
    (0^{L_b})^\frown\widehat z_\ast,&b\in G(p)\setminus\{a\},\\
    0^\omega,&b\notin G(p)
  \end{cases}
 \]
 for $b\neq a,\,j=0,1$.

In the \(a+1\)-st row of \(x^j\), use a prefix of length \(L_a\) that is $0$ except for \(z_\ast(0)+1\) at coordinate \(k_j\). Append \((z_\ast(1)+1,z_\ast(2)+1,\ldots)\). This row decodes to \(z_\ast\) and contributes exactly one positive cell of paired index at most \(M\), namely \(n_j\). The other positive rows contribute none at paired indices at most \(M\). Therefore \(x^0,x^1\in X_D(p)\), agree outside row \(a+1\), and have \(m_{x^j}=e_{n_j}\), where \(e_n(t)=\mathbf 1_{\{n\}}(t)\).

With \(k_0\) fixed, varying \(k_1\ne k_0\) gives
\[
	e_{2\langle a,k_1\rangle+1}-e_{2\langle a,k_0\rangle+1} \ \in\ \Delta_a(p,\Psi).
\]
Every finite subfamily is linearly independent by evaluation at the distinct coordinates \(2\langle a,k_1\rangle+1\). Thus \(V_a(p,\Psi)\) is infinite-dimensional for every computable \(p\) and every \(a\in G(p)\).

For any \(f\) with domain \(D\), this \(\Psi\) is the target spine of a reduction \(H_f\le_{\mathrm W}H_f\). Let \(a(b)\) be a computable index for \(n\mapsto\varphi_b(2n)\), obtained by parameter insertion. Define \(K\) and \(P\) by
\[
\begin{aligned}
  \pi_0(K(x))&=\Psi(x),&
  \pi_{b+1}(K(x))&=\pi_{a(b)+1}(x),\\
  P(\langle x,\langle b,y\rangle\rangle)&=\langle a(b),y\rangle .
\end{aligned}
\]
If \(x\in X_D\) has spine \(p\) and \(b\in G(\Psi(x))\), then \(\varphi_{a(b)}(n)=\Psi(x)(2n)=p(n)\) for every \(n\). Hence \(a(b)\in G(p)\), and the copied row decodes to a member of \(D\). This proves \(K(x)\in X_D\). For every \(\langle b,y\rangle\in H_f(K(x))\), the row equality gives \(y\in f(\zeta(\pi_{a(b)+1}(x)))\), and therefore the output of \(P\) lies in \(H_f(x)\).
\end{example}

\begin{remark}[Overtness and the choice of reduction witness]\label{rem:witness-choice}
For a specified witness of \(H_f\le_{\mathrm W}H_g\), computable overtness of \(D=\operatorname{dom}(f)\) and the finite-dimensional condition on its target spine are incomparable. On \(D=\{0^\omega\}\), one has \(\operatorname{pre}(D)=\{0^n:n\in\mathbb N\}\), which is computably enumerable, while the self-reduction of \Cref{ex:FDHadditional} fails the condition at every computable spine. For a noncomputable \(A\), take \(D=\{A\}\) and the identity reduction \(H_f\le_{\mathrm W}H_f\). Its target spine is \(x\mapsto\pi_0(x)\), which has \(V_a(p,\Psi)=\{0\}\) on every fixed spine. \Cref{cor:singleton} gives that \(\{A\}\) is non-overt.

For nonempty \(D\), one has
\[
 	f\le_{\mathrm W}g \iff \text{some witness of }H_f\le_{\mathrm W}H_g \text{ satisfies \Cref{thm:main}}.
\]
The reverse direction is \Cref{thm:main}. For the forward direction, let \(K_0,P_0\) witness \(f\le_{\mathrm W}g\), and apply \Cref{lem:delay} to the partial computable map
\[
	U(x,a)=K_0\bigl(\zeta(\pi_{a+1}(x))\bigr).
\]
Use the instance transformer \(K\) given by \(\pi_0(K(x))=\pi_0(x)\) and \(\pi_{a+1}(K(x))=\Delta_U(x,a)\). For \(x\in X_D\) and \(a\in G(\pi_0(x))\), the stream \(z_a=\zeta(\pi_{a+1}(x))\) belongs to \(D\). Hence
\[
   \zeta(\pi_{a+1}(K(x)))=K_0(z_a)\in\operatorname{dom}(g).
\]
It follows that \(K(x)\in X_{\operatorname{dom}(g)}\). For a target answer \(\langle a,y\rangle\in H_g(K(x))\), use the output
\[
	P(\langle x,\langle a,y\rangle\rangle):=\langle a,P_0(\langle z_a,y\rangle)\rangle\in H_f(x).
\]
This is computable on the indicated inputs. The constructed witness preserves the spine, so all fixed-spine differences are $0$. If \(D=\varnothing\), then \(f\le_{\mathrm W}g\) and \(H_f\le_{\mathrm W}H_g\) hold vacuously, and the fixed-spine difference sets are empty.

If \(D\) is computably overt and \(H_f\le_{\mathrm W}H_g\), Uftring's cancellation theorem \cite[Thm.~3]{Uftring} and \Cref{prop:normal} give \(f\le_{\mathrm W}g\). The same implication holds on a noncomputable singleton by \Cref{cor:singleton}. In either case the construction just given provides a witness with $0$ variation. For the pairs from \Cref{thm:negative}, every witness of the corresponding helper reduction fails the condition of \Cref{thm:main}.
\end{remark}

\begin{remark}[Quantification of how weak the target Gödel query can be]\label{rem:QuanterG}
Let $G_{\rm fin}$ be the restriction of $G$ to finite-support binary streams. For $x \in X_D$, let $q=\Psi(x)$ and set
\[
    d_q(n)=(q(n+1)+q(n)) \,\operatorname{mod} \, 2.
\]
We note that $d_q$ is computable from $x$ and has finite support. From any $G_{\rm fin}$-answer $e$ on $d_q$ and the bit $q(0)$ computed from $x$, compile now an ordinary index $b$ for
\[
    q(n)=\bigl( q(0) + \sum_{k < n}\varphi_e(k) \bigr) \, \operatorname{mod} \, 2.
\]
Thus there exist problems $f,g$ with
\[
    f \star G \leq_{\rm W} g \star G_{\rm fin} \, \land \, f \not{\leq}_{\rm W} g.
\]
By monotonicity the same holds by replacing $G$ with $G_{\rm fin}$ here. From a finite-support stream, $\mathsf{C}_{\mathbb N}$ can pick a cutoff by discarding each proposed cutoff when a later $1$ is seen. Compile the resulting finite prefix followed by $0$s. Hence $G_{\rm fin} \leq_{\rm W} \mathsf{C}_{\mathbb N}$. By \cite[Cor.~28]{Brattka23} $\mathsf{DIS}\not{\leq}_{\rm W} G$ and $\mathsf{DIS} \leq_{\rm W} \mathsf{LPO} \leq_{\rm W} \mathsf{C}_{\mathbb N}$. This gives strictness and shows that the restricted call cannot even compute $\mathsf{LPO}$.
\end{remark}

\begin{remark}[Compactification of the counterexample]
Our counterexample can be generalized. The source domain is homeomorphic to a convergent sequence with its limit. To see this: Write $t,m,w$ as binary tracks for the tag, marker and votes respectively. At tag $i$, require
\[
    t=e_i, \, m \in M, \, m \upharpoonright i = 0^i,\, w \in V, \, w \upharpoonright i = 1^i.
\]
Now include $z_{\infty}=(0^\omega,0^\omega,1^\omega)$ in the ambient domain. Put the vote at a fixed coordinate such as $3\langle a,j\rangle +2$, independently of the tag. In the transformer $\Psi$, read the position of the first $1$ on the tag track and output $0$ at stages at which none has been seen.

The proof of \Cref{lem:voter-behavior} still applies to that. Indeed, the limit point supplies $1$ at every vote and each fixed-tag class is compact. In \Cref{lem:tag-failure} choose now $N\geq i$ and put the ''fresh'' vetoes at vote positions whose track indices are at least $i$. All other finite avoidance requirements still leave infinitely many possible coordinates. Consequently the chosen witnesses satisfy $z_i \to z_\infty$, and $D=\{z_i \mid i \in \mathbb N\} \cup \{z_\infty\}$ is compact. Each candidate still fails at its assigned $z_i$.
\end{remark}

\begin{corollary}[Injectivity failure on a comparable pair]\label{cor:InjFail}
There exists a countably infinite closed discrete set $D\subseteq \B$, and problems $f,g:\subseteq \B \rightrightarrows \B$ with $\dom(f)=D$, such that
\[
    g<_{\mathrm W}f\quad\text{and}\quad g\star G\equiv_{\mathrm W}f\star G.
\]
\end{corollary}
\begin{proof}
In the countable-domain construction of \Cref{thm:equivalence}, use
\[
    \Theta(x)=\pi_0(x)\oplus\Psi(x)
\]
as the target stream. A synchronized lift for \(\Theta\) would give one for \(\Psi\) by compiling its odd projection, so no such lift exists. Now let \(g(\langle b,x\rangle)=H_f(x)\) on pairs with \(\varphi_b=\Theta(x)\). From \(b\), compile an index \(a\) for the even projection, namely \(\pi_0(x)\). Query \(f\) on \(\zeta(R_a(x))\), then pair its answer with \(a\). This gives \(g\le_{\mathrm W} f\). The transfer argument still gives \(f\nleq_{\mathrm W}g\).
\end{proof}

\textbf{Acknowledgments } The author thanks Patrick Uftring for a fruitful discussion on first attempts of constructing a counterexample to \cite[Question~1]{Uftring}.

\textbf{Statement } UniBwM-ChatGPT6.1-Terra was used to proofread the final version of the preprint [pointed at misstate of cardinality for the fibres of $\Psi$ in \Cref{prop:independent} [Original: ''The fibres of \(\Psi\) on \(X_0\) are closed and countable'']; gave warning that \Cref{rem:QuanterG} misses a mathematical step as \Cref{thm:negative} gives eventually constant binary outputs, which the author fixed by defining $d_q$ and computing $q(0)$ first; it also pointed at proving a failure of order reflection in \Cref{cor:InjFail} is unnecessary as it is already proved in \Cref{thm:negative}; apart from that it pointed at some typos]; it was also used to sketch the Python code for plotting \Cref{fig:evt-cand-vetoes} and \Cref{fig:tag-failure}, based on an precise and extensive prompt for the mathematical content of it by the author. The Python code was then revised and optimized by the author. In general, the author takes full responsibility for the logical corrections needed in sequence and the content of this work.

\textbf{Conflict of interest } The author declares no conflict of interest.

\printbibliography

\end{document}